\documentclass[a4paper,10pt]{amsart}

\newif\ifshowconclusion
\showconclusionfalse 

\usepackage[
  a4paper,
  top=3cm,bottom=2cm,left=4cm,right=4cm,
  marginparwidth=2.5cm,marginparsep=0.3cm
]{geometry}
\usepackage[T1]{fontenc}
\usepackage[utf8]{inputenc} 
\usepackage{lmodern}        
\usepackage[english]{babel}
\usepackage{microtype}

\usepackage{mathtools}      
\usepackage{amssymb}        
\usepackage{bm}
\usepackage{thmtools}      

\makeatletter
\@ifundefined{newcounteralias}{}{%
  \renewcommand\thmt@autorefsetup{%
    \@xa\def\csname\thmt@envname autorefname\@xa\endcsname\@xa{\thmt@thmname}%
  }%
}
\makeatother

\usepackage{graphicx}
\usepackage{subcaption}
\usepackage{booktabs}
\usepackage{tabularx}
\usepackage{enumitem}
\usepackage{framed}
\usepackage{needspace}     
\usepackage[ruled,linesnumbered]{algorithm2e}
\usepackage{tikz}
\usetikzlibrary{
  arrows.meta,backgrounds,calc,decorations.pathreplacing,
  positioning,shapes.geometric
}
\tikzset{
  vertex/.style={circle,draw,minimum size=5mm,inner sep=0pt},
  source/.style={vertex,fill=gray!35},
  non-source/.style={vertex,fill=white}
}

\usepackage[textsize=footnotesize]{todonotes}

\usepackage[numbers,sort&compress]{natbib}
\usepackage{xurl}
\usepackage[hidelinks]{hyperref}
\usepackage[nameinlink,noabbrev]{cleveref} 
\usepackage{orcidlink}     

\theoremstyle{plain}
\newtheorem{thm}{Theorem}[section]

\newtheorem{lem}[thm]{Lemma}

\newtheorem{cor}[thm]{Corollary}

\theoremstyle{definition}

\newtheorem{exmp}[thm]{Example}

\theoremstyle{remark}

\crefname{thm}{theorem}{theorems}
\Crefname{thm}{Theorem}{Theorems}
\crefname{lem}{lemma}{lemmas}
\Crefname{lem}{Lemma}{Lemmas}
\crefname{prop}{proposition}{propositions}
\Crefname{prop}{Proposition}{Propositions}
\crefname{cor}{corollary}{corollaries}
\Crefname{cor}{Corollary}{Corollaries}
\crefname{obs}{observation}{observations}
\Crefname{obs}{Observation}{Observations}
\crefname{conj}{conjecture}{conjectures}
\Crefname{conj}{Conjecture}{Conjectures}
\crefname{defn}{definition}{definitions}
\Crefname{defn}{Definition}{Definitions}
\crefname{prob}{problem}{problems}
\Crefname{prob}{Problem}{Problems}
\crefname{exmp}{example}{examples}
\Crefname{exmp}{Example}{Examples}
\crefname{rrule}{reduction rule}{reduction rules}
\Crefname{rrule}{Reduction Rule}{Reduction Rules}
\crefname{rem}{remark}{remarks}
\Crefname{rem}{Remark}{Remarks}
\crefname{algocf}{algorithm}{algorithms}
\Crefname{algocf}{Algorithm}{Algorithms}

\makeatletter
\renewcommand{\subsection}{\@startsection{subsection}{2}%
  {\z@}{.5\linespacing\@plus.7\linespacing}{.3\linespacing}%
  {\normalfont\bfseries}}

\renewcommand{\subsubsection}{\@startsection{subsubsection}{3}%
  {\z@}{.5\linespacing\@plus.7\linespacing}{.3\linespacing}%
  {\normalfont\itshape}}
\makeatother

\DeclarePairedDelimiter{\abs}{\lvert}{\rvert}

\newcommand{\PROB}[1]{\textnormal{\textsc{#1}}}

\newcommand{\problemdef}[3]{%
  \begingroup
  \setlength{\FrameSep}{6pt}
  \begin{framed}
    \noindent\PROB{#1}\par\smallskip
    \noindent\begin{tabularx}{\linewidth}{@{}>{\bfseries}l X@{}}
      Input:    & #2 \\
      Question: & #3
    \end{tabularx}
  \end{framed}
  \endgroup
}

\newcommand{\CountDistinctTreesTC}{\PROB{CountDistinctTrees\mbox{-}TC}}

\makeatletter
\renewcommand{\@settitle}{%
  \begin{center}
    \normalfont\Large\scshape\@title\par
  \end{center}%
}
\renewcommand{\@setauthors}{%
  \vspace{\smallskipamount}
  \begin{center}
    \normalfont\footnotesize
    \author@andify\authors
    \MakeUppercase{\authors}\par
  \end{center}%
}
\renewcommand{\@setaddresses}{%
  \par\nobreak\begingroup
  \footnotesize
  \interlinepenalty\@M
  \def\author##1{\nobreak\addvspace\bigskipamount}%
  \def\address##1##2{\begingroup
    \par\addvspace\bigskipamount
    \def\\{\par\nobreak}%
    {\scshape\ignorespaces##2\par}%
  \endgroup}%
  \def\curraddr##1##2{\begingroup
    \@ifnotempty{##2}{\nobreak\curraddrname\/:\space##2\par}%
  \endgroup}%
  \def\email##1##2{\begingroup
    \@ifnotempty{##2}{\nobreak\emailaddrname\/:\space
      \href{mailto:##2}{\ttfamily\nolinkurl{##2}}\par}%
  \endgroup}%
  \def\urladdr##1##2{\begingroup
    \@ifnotempty{##2}{\nobreak\urladdrname\/:\space\ttfamily##2\par}%
  \endgroup}%
  \addresses
  \endgroup
}
\makeatother

\newcommand{\articletitle}{Number of Distinct Trees Displayed by a Tree-Child Network}
\title[Number of Distinct Trees Displayed by a Tree-Child Network]{\articletitle} 

\author[Yukihiro Murakami]{Yukihiro Murakami~\orcidlink{0000-0003-1355-5884}}
\address{Yukihiro Murakami\\
  Delft Institute of Applied Mathematics\\
  Delft University of Technology\\
  Mekelweg 4\\
  2628 CD Delft, the Netherlands}
\email{y.murakami@tudelft.nl}

\date{} 
\hypersetup{
  pdftitle={\articletitle},
  pdfauthor={Yukihiro Murakami}
}

\makeatletter
\renewcommand{\paragraph}{%
  \@startsection{paragraph}{4}%
    {\z@}{3.25ex \@plus 1ex \@minus .2ex}{-1em}%
    {\normalfont\normalsize\bfseries}%
}
\makeatother

\begin{document}

\begin{abstract}
  Let~$N$ be a tree-child network and let~$S$ be a minimal tree-child sequence that reduces~$N$.
  We show that the tree-child networks on the same leaf set displayed by~$N$ are exactly the networks constructed from the subsequences of~$S$ that keep every first coordinate.
  The displayed trees are those obtained by keeping exactly one occurrence of each first coordinate.
  Using this characterization, we prove that counting the distinct trees displayed by a binary tree-child network is $\#P$-complete, even when every displayed tree is a caterpillar.
  This settles an open problem of Semple and Wicke and shows that the base-tree counting problem posed by Francis and Steel is $\#P$-hard.
\end{abstract}

\maketitle

\section{Introduction}

Phylogenetic networks, henceforth called networks, are used to elucidate the evolutionary history of species.
In addition to evolution by vertical descent, networks can also represent reticulate events, such as hybridization, horizontal gene transfer, and recombination events~\cite{huson-rupp-scornavacca,bapteste-networks}.
Such an event is represented by a \emph{reticulation}, a vertex with more than one parent.
While the species-level evolutionary history may be captured faithfully by a network, different genes sampled from the same set of species can have different evolutionary histories, typically called \emph{gene trees}.
This is because, at each reticulate event, genetic material is inherited from only one of the two parent species.

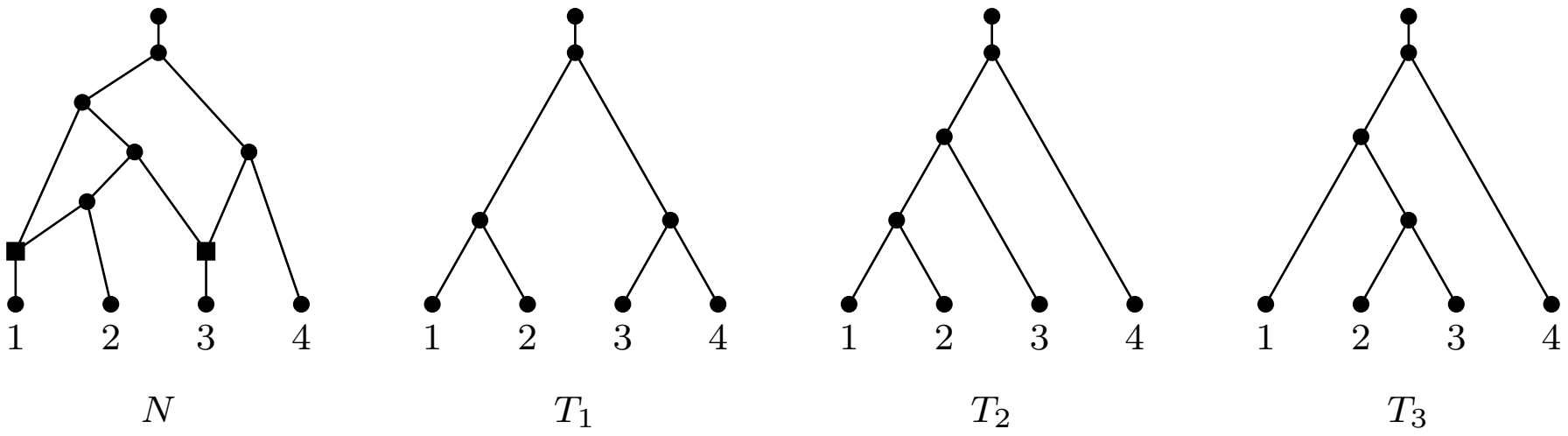
\begin{figure}[htbp]
  \centering
  \begin{tikzpicture}[
      x=0.72cm,y=0.5cm,
      v/.style={circle,fill=black,draw=black,inner sep=0pt,minimum size=3.2pt},
      ret/.style={rectangle,fill=black,draw=black,inner sep=0pt,minimum size=3.6pt},
      e/.style={line width=0.5pt},
      leaflabel/.style={font=\footnotesize,below=1pt},
      panel/.style={font=\footnotesize,align=center,anchor=north}
    ]
    \def\basecoords{%
      \coordinate (rho) at (1.5,4.35);
      \coordinate (t)   at (1.5,3.8);
      \coordinate (l1)  at (0,0);
      \coordinate (l2)  at (1,0);
      \coordinate (l3)  at (2,0);
      \coordinate (l4)  at (3,0);
    }
    \def\leaves{%
      \foreach \i in {1,2,3,4} {\node[v] at (l\i) {}; \node[leaflabel] at (l\i) {$\i$};}
    }

    \begin{scope}
      \basecoords
      \coordinate (u)  at (0.7,3.05);
      \coordinate (w)  at (1.25,2.3);
      \coordinate (z)  at (2.45,2.3);
      \coordinate (v)  at (0.75,1.55);
      \coordinate (h1) at (0,0.8);
      \coordinate (h3) at (2,0.8);
      \draw[e] (rho)--(t) (t)--(u) (t)--(z) (u)--(h1) (u)--(w) (w)--(v) (w)--(h3)
               (v)--(h1) (v)--(l2) (z)--(h3) (z)--(l4) (h1)--(l1) (h3)--(l3);
      \foreach \vtx in {rho,t,u,w,z,v} {\node[v] at (\vtx) {};}
      \foreach \vtx in {h1,h3} {\node[ret] at (\vtx) {};}
      \leaves
      \node[panel] at (1.5,-1.15) {$N$};
    \end{scope}

    \begin{scope}[xshift=3.15cm]
      \basecoords
      \coordinate (c) at (0.5,1.27);
      \coordinate (d) at (2.5,1.27);
      \draw[e] (rho)--(t) (t)--(c) (t)--(d) (c)--(l1) (c)--(l2) (d)--(l3) (d)--(l4);
      \foreach \vtx in {rho,t,c,d} {\node[v] at (\vtx) {};}
      \leaves
      \node[panel] at (1.5,-1.15) {$T_1$};
    \end{scope}

    \begin{scope}[xshift=6.30cm]
      \basecoords
      \coordinate (s) at (1,2.53);
      \coordinate (c) at (0.5,1.27);
      \draw[e] (rho)--(t) (t)--(s) (t)--(l4) (s)--(c) (s)--(l3) (c)--(l1) (c)--(l2);
      \foreach \vtx in {rho,t,s,c} {\node[v] at (\vtx) {};}
      \leaves
      \node[panel] at (1.5,-1.15) {$T_2$};
    \end{scope}

    \begin{scope}[xshift=9.45cm]
      \basecoords
      \coordinate (s) at (1,2.53);
      \coordinate (d) at (1.5,1.27);
      \draw[e] (rho)--(t) (t)--(s) (t)--(l4) (s)--(l1) (s)--(d) (d)--(l2) (d)--(l3);
      \foreach \vtx in {rho,t,s,d} {\node[v] at (\vtx) {};}
      \leaves
      \node[panel] at (1.5,-1.15) {$T_3$};
    \end{scope}
  \end{tikzpicture}
  \caption{A tree-child network~$N$ on~$\{1,2,3,4\}$ with two reticulations and the three trees~$T_1,T_2,T_3$ that it displays. Edges are directed downwards, and the squares are reticulations. Two of the four parent choices give~$T_1$.}
  \label{fig:Display}
\end{figure}

In the network, the history of a gene therefore corresponds to a choice of one parent at each reticulation.
Given a binary network (every vertex other than the root and the leaves has degree~$3$) with~$r$ reticulations, there are~$2^r$ such choices (see \Cref{fig:Display} for an example where~$r=2$).
Each such choice gives rise to a tree which is \emph{displayed} by the network.
It is possible for a network to display the same tree under different parent choices, as shown in \Cref{fig:Display}.
So in practice, not every network displays exactly~$2^r$ distinct trees. This naturally gives rise to the following question.
How many trees are displayed by a network with~$r$ reticulations?

\problemdef{CountDistinctTrees}
  {A network~$N$ on leaf set~$X$.}
  {How many distinct rooted trees on~$X$ does~$N$ display?}

Linz, St.~John, and Semple~\cite{linz-stjohn-semple} showed that \PROB{CountDistinctTrees} is~$\#P$-hard, even for binary network inputs.
One of the goals of this paper is to show that it remains~$\#P$-hard even for binary \emph{tree-child} networks.

\paragraph{Tree-child networks.}
A network is \emph{tree-child} if each non-leaf vertex has a child that is not a reticulation~\cite{cardona-rossello-valiente}.
This condition has strong structural consequences.
For instance, the subnetworks induced on triples of leaves, called \emph{trinets}, determine a binary tree-child network with at least three leaves~\cite{van-iersel-moulton-trinets}, and related encoding results use subnetworks obtained by deleting reticulation edges~\cite{murakami-mlls} or inter-taxa distances~\cite{bordewich-semple-distances}.
Every tree-child network can also be \emph{reduced} by a so-called \emph{tree-child sequence}.\footnote{Such sequences were introduced by Linz and Semple~\cite{linz-semple-attaching} in their study of \PROB{HybridizationNumber} with tree-child network outputs.}
Roughly speaking, such a sequence reduces the network to a single leaf by successively picking \emph{cherries} and \emph{reticulated cherries}, which are subgraphs on two leaves.

A closely related problem to \PROB{CountDistinctTrees} is \PROB{TreeContainment}, which asks whether a given network displays a given tree.
While this problem is NP-complete for binary networks~\cite{kanj-tree-containment}, it is polynomial-time solvable for binary tree-child networks~\cite{van2010locating}.
Linear-time algorithms have subsequently been found using bottom-up decompositions \cite{gunawan2018solving} and tree-child sequences \cite{janssen-murakami}.
Since \PROB{TreeContainment} can be solved in polynomial time for binary tree-child networks, the following counting problem is in~$\#P$.

\problemdef{\CountDistinctTreesTC}
  {A binary tree-child network~$N$ on leaf set~$X$.}
  {How many distinct rooted binary trees on~$X$ does~$N$ display?}

\paragraph{Related works.}
For certain classes of networks, the number of displayed trees is known exactly or can be bounded.
A binary network with~$r$ reticulations displays exactly~$2^r$ distinct trees if it is \emph{normal}, meaning it is tree-child and no edge has an alternative directed path between its endpoints~\cite[Theorem~3.3]{willson}.
A binary tree-child network on~$n\ge 2$ leaves displays at most~$2^{n-1}-1$ distinct trees, and this bound is sharp~\cite{murakami-semple}.
For such networks with~$r\ge 2$ reticulations and without underlying $C_3$'s (triangles), Semple and Wicke~\cite{semple-wicke} established sharp lower bounds in terms of~$r$: it displays at least $2^{r/2}$ and at least~$\frac{3}{2\sqrt{2}}2^{r/2}$ distinct trees if $r$ is even and odd, respectively.
Basire~\cite[Theorem~4.3]{basire} gave an exact counting formula for binary tree-child networks using so-called \emph{weakening reticulations}.

\paragraph{Our contributions.}
Fix a tree-child network~$N$ on~$X$, where~$\abs X\ge 2$, and a minimal tree-child sequence~$S$ that reduces~$N$.
We show that the subsequences of~$S$ that keep at least one occurrence of each first coordinate are exactly the set of tree-child networks on~$X$ displayed by~$N$ (\Cref{thm:SeqTo}).
Keeping exactly one occurrence of each first coordinate gives precisely the displayed trees (\Cref{cor:TreeSubseq}).

Using this characterization, we prove that \CountDistinctTreesTC{} is $\#P$-complete under polynomial-time Turing reductions from \PROB{CountIndependentSets}, the problem of counting the number of distinct independent sets of a given finite simple cubic graph (\Cref{thm:CDTHard}).
This holds even when every reticulation has a leaf child and all tree nodes lie on a single directed path, so that every displayed tree is a caterpillar.

Francis and Steel~\cite{francis-steel} posed a question on how many distinct \emph{base trees} a given network has.
A base tree is a tree on the same leaf set with a subdivision which spans the network.
Hayamizu~\cite[Problem~7.2]{hayamizu2021structure} conjectured that counting base trees is $\#P$-complete.
Since a binary tree-child network displays precisely its base trees~\cite{semple-base-trees}, our result shows that the problem of counting base trees is~$\#P$-hard.

\paragraph{Independent work.}
While preparing this manuscript, on 14 December 2026, we learned of a preprint on Hexagon in which Mislan~\cite{mislan} independently shows that \CountDistinctTreesTC{} is $\#P$-complete.
On 15 December 2026, we also learned of a preprint on arXiv in which Pons Viver~\cite{pons-viver} independently shows the same result.

\paragraph{Structure.}
In \Cref{sec:Prelim}, we give the necessary definitions, including tree-child sequences and valid subsequences.
In \Cref{sec:Characterization}, we show that the valid subsequences of a minimal complete tree-child sequence for a tree-child network~$N$ give exactly the tree-child networks on the same leaf set displayed by~$N$ (\Cref{thm:SeqTo}), and that the tree subsequences give exactly the displayed trees (\Cref{cor:TreeSubseq}).
In \Cref{sec:SharpP}, we show that \CountDistinctTreesTC{} is~$\#P$-complete (\Cref{thm:CDTHard}).
We illustrate the reduction on~$K_4$ in \Cref{subsec:K4}.

\section{Preliminaries}\label{sec:Prelim}

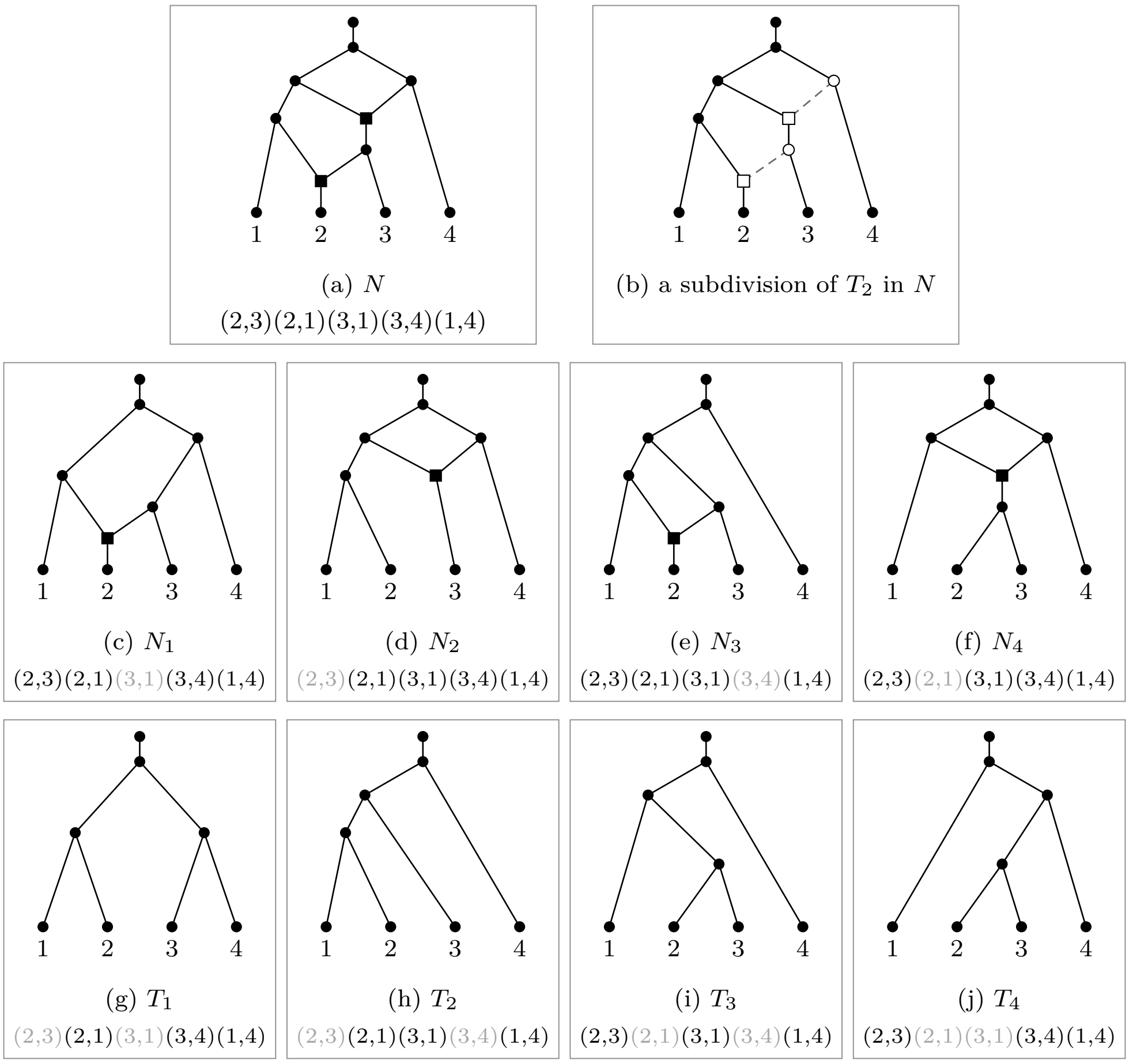
\begin{figure}[htbp]
  \centering
  \begin{tikzpicture}[
      x=0.74cm,y=0.48cm,
      v/.style={circle,fill=black,draw=black,inner sep=0pt,minimum size=3.2pt},
      w/.style={circle,fill=white,draw=black,inner sep=0pt,minimum size=3.6pt},
      ret/.style={rectangle,fill=black,draw=black,inner sep=0pt,minimum size=3.6pt},
      wret/.style={rectangle,fill=white,draw=black,inner sep=0pt,minimum size=3.9pt},
      e/.style={line width=0.5pt},
      cut/.style={line width=0.5pt,densely dashed,black!60},
      leaflabel/.style={font=\footnotesize,below=1pt},
      panel/.style={font=\footnotesize,align=center,anchor=north,inner xsep=0pt,
                    execute at begin node={\thinmuskip=0mu\relax}},
      panel border/.style={execute at begin scope={
        \draw[black!45,line width=0.35pt]
          ([xshift=-#1]1.5,4.95) rectangle ([xshift=#1]1.5,-3.15);
      }},
      panel border/.default=1.56cm
    ]
    \def\netcoords{%
      \coordinate (rho) at (1.5,4.55);
      \coordinate (a)   at (1.5,3.95);
      \coordinate (q)   at (0.6,3.15);
      \coordinate (b)   at (2.4,3.15);
      \coordinate (u)   at (0.3,2.25);
      \coordinate (r3)  at (1.7,2.25);
      \coordinate (t)   at (1.7,1.5);
      \coordinate (r2)  at (1,0.75);
      \coordinate (l1)  at (0,0);
      \coordinate (l2)  at (1,0);
      \coordinate (l3)  at (2,0);
      \coordinate (l4)  at (3,0);
    }
    \def\leaves{%
      \foreach \i in {1,2,3,4} {\node[v] at (l\i) {}; \node[leaflabel] at (l\i) {$\i$};}
    }

    \begin{scope}[xshift=2.45cm,panel border=2.10cm]
      \netcoords
      \draw[e] (rho)--(a) (a)--(b) (a)--(q) (b)--(l4) (b)--(r3) (q)--(r3) (q)--(u)
               (r3)--(t) (t)--(l3) (t)--(r2) (u)--(r2) (u)--(l1) (r2)--(l2);
      \foreach \p in {rho,a,b,q,t,u} {\node[v] at (\p) {};}
      \foreach \p in {r3,r2} {\node[ret] at (\p) {};}
      \leaves
      \node[panel] at (1.5,-1.2) {(a) $N$\\[2pt]$(2,3)(2,1)(3,1)(3,4)(1,4)$};
    \end{scope}

    \begin{scope}[xshift=7.30cm,panel border=2.10cm]
      \netcoords
      \draw[cut] (b)--(r3) (t)--(r2);
      \draw[e] (rho)--(a) (a)--(b) (a)--(q) (b)--(l4) (q)--(r3) (q)--(u)
               (r3)--(t) (t)--(l3) (u)--(r2) (u)--(l1) (r2)--(l2);
      \foreach \p in {rho,a,q,u} {\node[v] at (\p) {};}
      \foreach \p in {b,t} {\node[w] at (\p) {};}
      \foreach \p in {r3,r2} {\node[wret] at (\p) {};}
      \leaves
      \node[panel] at (1.5,-1.2) {(b) a subdivision of~$T_2$ in~$N$};
    \end{scope}

    \begin{scope}[yshift=-4.10cm,panel border]
      \netcoords
      \draw[e] (rho)--(a) (a)--(b) (a)--(u) (b)--(l4) (b)--(t)
               (t)--(l3) (t)--(r2) (u)--(r2) (u)--(l1) (r2)--(l2);
      \foreach \p in {rho,a,b,t,u} {\node[v] at (\p) {};}
      \node[ret] at (r2) {};
      \leaves
      \node[panel] at (1.5,-1.2) {(c) $N_1$\\[2pt]\scriptsize$(2,3)(2,1)\textcolor{black!35}{(3,1)}(3,4)(1,4)$};
    \end{scope}

    \begin{scope}[xshift=3.25cm,yshift=-4.10cm,panel border]
      \netcoords
      \draw[e] (rho)--(a) (a)--(q) (a)--(b) (q)--(u) (q)--(r3)
               (b)--(r3) (b)--(l4) (u)--(l1) (u)--(l2) (r3)--(l3);
      \foreach \p in {rho,a,q,b,u} {\node[v] at (\p) {};}
      \node[ret] at (r3) {};
      \leaves
      \node[panel] at (1.5,-1.2) {(d) $N_2$\\[2pt]\scriptsize$\textcolor{black!35}{(2,3)}(2,1)(3,1)(3,4)(1,4)$};
    \end{scope}

    \begin{scope}[xshift=6.50cm,yshift=-4.10cm,panel border]
      \netcoords
      \draw[e] (rho)--(a) (a)--(l4) (a)--(q) (q)--(u) (q)--(t)
               (u)--(l1) (u)--(r2) (t)--(r2) (t)--(l3) (r2)--(l2);
      \foreach \p in {rho,a,q,u,t} {\node[v] at (\p) {};}
      \node[ret] at (r2) {};
      \leaves
      \node[panel] at (1.5,-1.2) {(e) $N_3$\\[2pt]\scriptsize$(2,3)(2,1)(3,1)\textcolor{black!35}{(3,4)}(1,4)$};
    \end{scope}

    \begin{scope}[xshift=9.75cm,yshift=-4.10cm,panel border]
      \netcoords
      \draw[e] (rho)--(a) (a)--(q) (a)--(b) (q)--(l1) (q)--(r3)
               (b)--(r3) (b)--(l4) (r3)--(t) (t)--(l2) (t)--(l3);
      \foreach \p in {rho,a,q,b,t} {\node[v] at (\p) {};}
      \node[ret] at (r3) {};
      \leaves
      \node[panel] at (1.5,-1.2) {(f) $N_4$\\[2pt]\scriptsize$(2,3)\textcolor{black!35}{(2,1)}(3,1)(3,4)(1,4)$};
    \end{scope}

    \begin{scope}[yshift=-8.20cm,panel border]
      \netcoords
      \coordinate (c12) at (0.5,2.25);
      \coordinate (c34) at (2.5,2.25);
      \draw[e] (rho)--(a) (a)--(c12) (a)--(c34) (c12)--(l1) (c12)--(l2) (c34)--(l3) (c34)--(l4);
      \foreach \p in {rho,a,c12,c34} {\node[v] at (\p) {};}
      \leaves
      \node[panel] at (1.5,-1.2) {(g) $T_1$\\[2pt]\scriptsize$\textcolor{black!35}{(2,3)}(2,1)\textcolor{black!35}{(3,1)}(3,4)(1,4)$};
    \end{scope}

    \begin{scope}[xshift=3.25cm,yshift=-8.20cm,panel border]
      \netcoords
      \draw[e] (rho)--(a) (a)--(l4) (a)--(q) (q)--(l3) (q)--(u) (u)--(l2) (u)--(l1);
      \foreach \p in {rho,a,q,u} {\node[v] at (\p) {};}
      \leaves
      \node[panel] at (1.5,-1.2) {(h) $T_2$\\[2pt]\scriptsize$\textcolor{black!35}{(2,3)}(2,1)(3,1)\textcolor{black!35}{(3,4)}(1,4)$};
    \end{scope}

    \begin{scope}[xshift=6.50cm,yshift=-8.20cm,panel border]
      \netcoords
      \draw[e] (rho)--(a) (a)--(l4) (a)--(q) (q)--(l1) (q)--(t) (t)--(l2) (t)--(l3);
      \foreach \p in {rho,a,q,t} {\node[v] at (\p) {};}
      \leaves
      \node[panel] at (1.5,-1.2) {(i) $T_3$\\[2pt]\scriptsize$(2,3)\textcolor{black!35}{(2,1)}(3,1)\textcolor{black!35}{(3,4)}(1,4)$};
    \end{scope}

    \begin{scope}[xshift=9.75cm,yshift=-8.20cm,panel border]
      \netcoords
      \draw[e] (rho)--(a) (a)--(l1) (a)--(b) (b)--(l4) (b)--(t) (t)--(l2) (t)--(l3);
      \foreach \p in {rho,a,b,t} {\node[v] at (\p) {};}
      \leaves
      \node[panel] at (1.5,-1.2) {(j) $T_4$\\[2pt]\scriptsize$(2,3)\textcolor{black!35}{(2,1)(3,1)}(3,4)(1,4)$};
    \end{scope}

  \end{tikzpicture}
  \caption{A binary tree-child network~$N$ on~$X=[4]$ and all the networks on~$X$ that it displays. Edges are directed downwards, and squares mark reticulations.
    (a)~The network~$N$ and its minimal complete tree-child sequence~$S$.
    (b)~Deleting the two dashed edges of~$N$ leaves a subdivision of~$T_2$. Suppressing its four white vertices gives the tree in~(h).
    (c)--(f)~The four displayed networks with one reticulation.
    (g)--(j)~The four displayed trees. In~(c)--(j), the pairs in black form the valid subsequence of~$S$ that constructs the network or tree.}
  \label{fig:Prelim}
\end{figure}

We introduce the notions used throughout the paper. 
See \Cref{fig:Prelim} for an illustration.
For a positive integer~$k$, we write~$[k]$ for the set~$\{1,\ldots,k\}$.
By a \emph{semi-binary phylogenetic network} on a non-empty set~$X$, we mean a finite directed acyclic graph with
\begin{itemize}
    \item a unique \emph{root} of indegree~$0$ and outdegree~$1$;
    \item \emph{tree nodes} of indegree~$1$ and outdegree~$2$;
    \item \emph{reticulations} of indegree at least~$2$ and outdegree~$1$; and
    \item \emph{leaves} of indegree~$1$ and outdegree~$0$, which are labelled bijectively by~$X$. 
\end{itemize}
Throughout the paper, a \emph{network} means a semi-binary phylogenetic network.
A network is \emph{binary} if every reticulation has indegree~$2$.
A network with no reticulations is a \emph{phylogenetic tree}, or simply a \emph{tree}.

A tree is a \emph{caterpillar} if all its tree nodes lie on a single directed path from the root to a leaf.
For example, the tree~$T_2$ in \Cref{fig:Display} is a caterpillar on four leaves.
In a caterpillar with at least two leaves, the two deepest leaves have the same parent and all other leaves have distinct depths.

For the remainder of the section, let~$N$ be a network on~$X$.
We write~$V(N)$ to denote the set of vertices of~$N$.

\paragraph{Tree-child network.}
We say that a network~$N$ is \emph{tree-child} if all non-leaf vertices of~$N$ have a child that is a tree node or a leaf.
We say that~$N$ is \emph{stack-free} if no reticulation of~$N$ has a reticulation as its child.
Every tree-child network is stack-free.

\paragraph{Suppression and subdivision.}
If a vertex~$v$ in a directed graph has a unique parent~$u$ and a unique child~$w$, we \emph{suppress}~$v$ by replacing the path~$u\to v \to w$ with the edge~$uw$.
A graph~$N'$ is a \emph{subdivision} of~$N$ if we can obtain~$N$ from~$N'$ by suppressing vertices of indegree~$1$ and outdegree~$1$.
Equivalently, we can obtain~$N'$ from~$N$ by repeatedly \emph{subdividing} an edge, by replacing it with a directed path of length~$2$.

\paragraph{Isomorphism and display.}
Let~$M$ be another network on~$X$.
The networks~$N$ and~$M$ are \emph{isomorphic}, denoted by~$N\cong M$, if there is a leaf-label-preserving bijection~$f:V(N)\rightarrow V(M)$ such that~$uv$ is an edge of~$N$ if and only if~$f(u)f(v)$ is an edge of~$M$.
We say that~$N$ \emph{displays}~$M$ if a subgraph of~$N$ is isomorphic to a subdivision of~$M$.
We consider the networks displayed by~$N$ up to leaf-label-preserving isomorphism.
For example, deleting the two dashed edges in \Cref{fig:Prelim}(b) and suppressing the four white vertices gives the tree~$T_2$ in~(h), so~$N$ displays~$T_2$.

\paragraph{Cherry-picking operations.}
Let~$x,y\in X$ be distinct leaves.
A \emph{cherry} $(x,y)$ (or~$(y,x)$) is a subgraph induced by the edges~$\{px,py\}$, where~$p$ is the common parent of~$x$ and~$y$.
A \emph{reticulated cherry}~$(x,y)$ is a subgraph induced by the edges~$\{p_xx,\allowbreak p_yp_x,\allowbreak p_yy\}$ where the parent~$p_x$ of~$x$ is a reticulation.

If~$(x,y)$ is a cherry in~$N$, we \emph{reduce}~$(x,y)$ by removing the leaf~$x$ and suppressing its parent~$p$.
If~$(x,y)$ is a reticulated cherry in~$N$, we \emph{reduce}~$(x,y)$ by removing the edge~$p_yp_x$ and suppressing~$p_y$. We also suppress~$p_x$ if its indegree becomes~$1$.

\paragraph{Tree-child sequence.} 
Let~$X$ be a non-empty set. 
A sequence $(x_1,y_1)\cdots(x_s,y_s)$ with $x_i,y_i\in X$ and $x_i\ne y_i$ for all~$i$ is a \emph{tree-child sequence} on~$X$ if
\begin{itemize}
    \item each element of~$X$ appears in the sequence as a first coordinate or a second coordinate,
    \item an element appearing as a second coordinate appears as a first coordinate in the remainder of the sequence or is the second coordinate of the last pair, that is, $y_i\in\{x_{i+1},\ldots,x_s,y_s\}$ for all~$i$, and
    \item an element appearing as a first coordinate does not appear as a second coordinate in the remainder of the sequence, that is, $x_i \ne y_j$ for all~$j\ge i+1$.
\end{itemize}
Let~$y$ be the second coordinate of the last pair of a tree-child sequence on~$X$.
By the third condition,~$y$ is not a first coordinate, and by the first two conditions, every other element of~$X$ is a first coordinate.
So a tree-child sequence on~$X$ has exactly~$\abs X-1$ distinct first coordinates, namely the elements of~$X\setminus\{y\}$.

Let~$N$ be tree-child. 
To \emph{apply} a pair~$(x,y)$ to a network is to reduce~$(x,y)$ if it is a cherry or a reticulated cherry of that network, and to leave the network unchanged otherwise.
For a sequence~$S$ of pairs, we write~$NS$ for the network obtained from~$N$ by applying the pairs of~$S$ in order, and we say that~$S$ \emph{reduces}~$N$ if~$NS$ is a tree on a single leaf.
We say that a tree-child sequence~$S$ on~$X$ is \emph{complete} for~$N$ if~$S$ reduces~$N$.
We say~$S$ is \emph{minimal} for~$N$ if every pair of~$S$ changes the network to which it is applied.
Every tree-child network on at least two leaves admits a complete tree-child sequence~\cite[Lemma~17]{janssen-murakami}.
Keeping only the pairs that change the network then gives a minimal complete tree-child sequence.
A network can admit more than one such sequence.
As the reduction is iterative, one can reverse the operation to reconstruct networks from tree-child sequences.

\begin{figure}[htbp]
  \centering
  \begin{tikzpicture}[
      x=0.5cm,y=0.38cm,
      v/.style={circle,fill=black,draw=black,inner sep=0pt,minimum size=3.2pt},
      ret/.style={rectangle,fill=black,draw=black,inner sep=0pt,minimum size=3.6pt},
      e/.style={line width=0.5pt},
      thickedge/.style={line width=1.6pt},
      leaflabel/.style={font=\footnotesize,below=1pt},
      panel/.style={font=\footnotesize,align=center,anchor=north}
    ]
    \def\netcoords{%
      \coordinate (rho) at (1.5,4.55);
      \coordinate (a)   at (1.5,3.95);
      \coordinate (q)   at (0.6,3.15);
      \coordinate (b)   at (2.4,3.15);
      \coordinate (u)   at (0.3,2.25);
      \coordinate (r3)  at (1.7,2.25);
      \coordinate (t)   at (1.7,1.5);
      \coordinate (r2)  at (1,0.75);
      \coordinate (l1)  at (0,0);
      \coordinate (l2)  at (1,0);
      \coordinate (l3)  at (2,0);
      \coordinate (l4)  at (3,0);
    }
    \newcommand{\leavesin}[1]{%
      \foreach \i in {#1} {\node[v] at (l\i) {}; \node[leaflabel] at (l\i) {$\i$};}
    }

    \begin{scope}[xshift=0cm]
      \netcoords
      \draw[e] (rho)--(l4);
      \node[v] at (rho) {};
      \leavesin{4}
      \node[panel] at (1.5,-1.2) {(a)};
    \end{scope}

    \begin{scope}[xshift=2.25cm]
      \netcoords
      \draw[e] (rho)--(a) (a)--(l4);
      \draw[thickedge] (a)--(l1);
      \foreach \p in {rho,a} {\node[v] at (\p) {};}
      \leavesin{1,4}
      \node[panel] at (1.5,-1.2) {(b)~$(1,4)$};
    \end{scope}

    \begin{scope}[xshift=4.50cm]
      \netcoords
      \draw[e] (rho)--(a) (a)--(l1) (a)--(b) (b)--(l4);
      \draw[thickedge] (b)--(l3);
      \foreach \p in {rho,a,b} {\node[v] at (\p) {};}
      \leavesin{1,3,4}
      \node[panel] at (1.5,-1.2) {(c)~$(3,4)$};
    \end{scope}

    \begin{scope}[xshift=6.75cm]
      \netcoords
      \draw[e] (rho)--(a) (a)--(q) (a)--(b) (q)--(l1) (b)--(r3) (b)--(l4) (r3)--(l3);
      \draw[thickedge] (q)--(r3);
      \foreach \p in {rho,a,q,b} {\node[v] at (\p) {};}
      \node[ret] at (r3) {};
      \leavesin{1,3,4}
      \node[panel] at (1.5,-1.2) {(d)~$(3,1)$};
    \end{scope}

    \begin{scope}[xshift=9.00cm]
      \netcoords
      \draw[e] (rho)--(a) (a)--(q) (a)--(b) (q)--(u) (q)--(r3) (b)--(r3) (b)--(l4) (r3)--(l3) (u)--(l1);
      \draw[thickedge] (u)--(l2);
      \foreach \p in {rho,a,q,b,u} {\node[v] at (\p) {};}
      \node[ret] at (r3) {};
      \leavesin{1,2,3,4}
      \node[panel] at (1.5,-1.2) {(e)~$(2,1)$};
    \end{scope}

    \begin{scope}[xshift=11.25cm]
      \netcoords
      \draw[e] (rho)--(a) (a)--(b) (a)--(q) (b)--(l4) (b)--(r3) (q)--(r3) (q)--(u)
               (r3)--(t) (t)--(l3) (u)--(r2) (u)--(l1) (r2)--(l2);
      \draw[thickedge] (t)--(r2);
      \foreach \p in {rho,a,b,q,t,u} {\node[v] at (\p) {};}
      \foreach \p in {r3,r2} {\node[ret] at (\p) {};}
      \leavesin{1,2,3,4}
      \node[panel] at (1.5,-1.2) {(f)~$(2,3)$};
    \end{scope}
  \end{tikzpicture}
  \caption{
    Constructing~$M_S$ from $S=(2,3)(2,1)(3,1)(3,4)(1,4)$, the sequence from \Cref{fig:Prelim}.
    Starting from the single leaf~$4$ in~(a), the pairs of~$S$ are added in reverse order, and the thick edge is the edge added with the pair shown.
    The network~$M_S$ in~(f) is the network~$N$ of \Cref{fig:Prelim}(a).}
  \label{fig:Construct}
\end{figure}
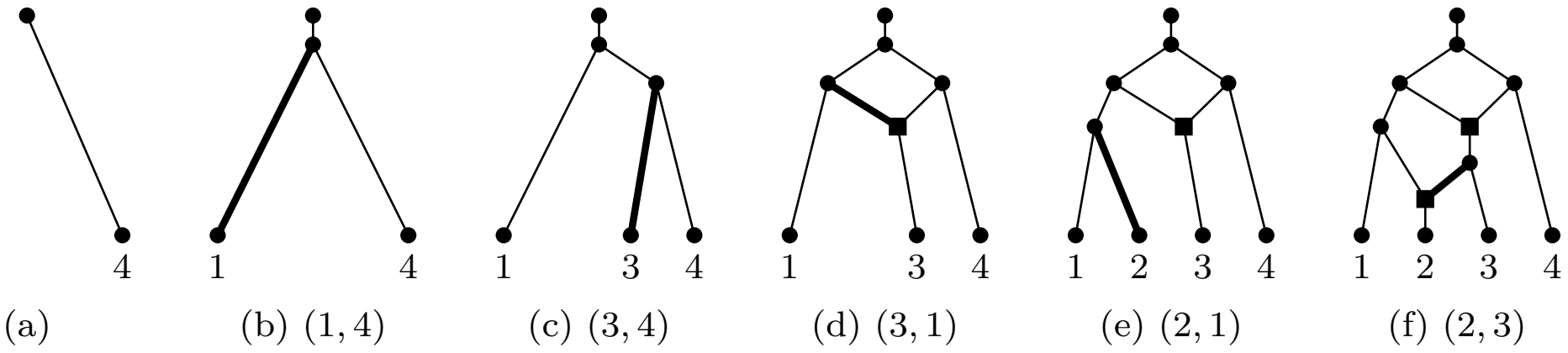

\paragraph{Constructing tree-child networks from tree-child sequences.}
For a tree-child sequence~$S=(x_1,y_1)\cdots(x_s,y_s)$ on~$X$, we define a network~$M_S$ on~$X$ using the~$(1a,2b)$-construction of \cite{janssen-murakami}.
Start with the tree on the single leaf~$y_s$ and add the pairs of~$S$ in reverse order.
To add a pair~$(x,y)$, subdivide the edge into~$y$ with a new vertex~$q$.
If~$x$ is not yet a leaf, then add~$x$ as a child of~$q$.
If~$x$ is a leaf whose parent is a reticulation~$r$, then add the edge~$qr$.
Otherwise, subdivide the edge into~$x$ with a new vertex~$r$ and add the edge~$qr$.
See \Cref{fig:Construct} for an example.
By \cite[Lemma~16]{janssen-murakami}, the resulting network~$M_S$ is tree-child and hence stack-free.
Reducing the pairs of~$S$ in order undoes the construction step by step, so~$S$ is minimal and complete for~$M_S$.
In particular, every tree-child sequence on~$X$ is complete for some tree-child network on~$X$.

\paragraph{Valid subsequences.}
Let~$S$ be a tree-child sequence on~$X$.
We say that a subsequence~$S'$ of~$S$ is \emph{valid} if it 
contains~$|X|-1$ distinct first coordinates.
We call a valid subsequence a \emph{tree subsequence} if it consists of exactly~$|X|-1$ pairs, that is, if no first coordinate is repeated.

\begin{exmp}\label{ex:valid-subsequences}
    The sequence~$(2,3)(2,1)(3,1)(3,4)(1,4)$ is a minimal complete tree-child sequence for the network on~$X = [4]$ in \Cref{fig:Prelim}(a).
    The valid subsequences $(2,3)(2,1)(3,4)(1,4)$ and $(2,1)(3,1)(3,4)(1,4)$ give the networks~$N_1$ and~$N_2$ in \Cref{fig:Prelim}(c) and~(d), respectively.
    The subsequence~$(2,1)(3,1)(1,4)$ is a tree subsequence and gives~$T_2$ in~(h).
    The subsequence~$(3,1)(3,4)(1,4)$ is not a valid subsequence, as it does not contain a pair with~$2$ as the first coordinate.
\end{exmp}

\section{Characterizing displayed tree-child networks from a single sequence}\label{sec:Characterization}

Fix a minimal complete tree-child sequence~$S$ for a tree-child network~$N$ on~$X$, where~$\abs X\ge 2$.
We show that, up to isomorphism, the tree-child networks on~$X$ displayed by~$N$ are exactly the networks~$M_Q$ constructed from valid subsequences~$Q$ of~$S$ (\Cref{thm:SeqTo}).
Restricting to tree subsequences gives the displayed trees (\Cref{cor:TreeSubseq}).

\begin{lem}\label{lem:ValidIsValid}
    Let~$S$ be a tree-child sequence on~$X$, where~$\abs X\ge 2$.
    Then every valid subsequence of~$S$ is a tree-child sequence on~$X$.
\end{lem}
\begin{proof}
    Let~$Q$ be a valid subsequence of~$S$ and let~$(x,y)$ be its final pair.
    Since~$Q$ is a subsequence of~$S$, no first coordinate of~$Q$ appears as a second coordinate later in~$Q$.
    In particular,~$y$ is not a first coordinate of~$Q$.
    As~$Q$ is valid, it has~$\abs X-1$ distinct first coordinates, which are therefore exactly the elements of~$X\setminus\{y\}$.
    Hence every element of~$X$ appears in~$Q$.
    Moreover, every second coordinate of~$Q$ is either~$y$ or a first coordinate of~$Q$, and in the latter case it is the first coordinate of a later pair of~$Q$ by the third condition.
    So~$Q$ is a tree-child sequence on~$X$.
\end{proof}

\begin{lem}\label{lem:CompletionReduces}
    Let~$M$ be a tree-child network on~$X$ and let~$Q$ be a complete tree-child sequence for~$M$.
    If~$Q$ is a subsequence of a tree-child sequence~$S$ on~$X$, then~$S$ is also complete for~$M$.
\end{lem}
\begin{proof}
    By \cite[Corollary~4]{janssen-murakami}, a subgraph of~$MQ$ is a subdivision of~$MS$ up to isomorphism.
    Since~$MQ$ is a tree on a single leaf, so is~$MS$. Thus~$S$ reduces~$M$.
\end{proof}

We use the display criterion of Janssen and Murakami~\cite[Theorem~6]{janssen-murakami} (in their paper,~$M$ was called a \emph{subnetwork} of~$N$ when~$N$ displays~$M$).
We state it for a single sequence.
In this form, the ``only if'' direction is~\cite[Corollary~3]{janssen-murakami}, and the ``if'' direction follows from~\cite[Lemmas~15 and~19]{janssen-murakami}.

\begin{lem}\label{lem:SummaryJanMur}
    Let~$N,M$ be tree-child networks on the same leaf set~$X$, where~$\abs X\ge 2$, and let~$S$ be a minimal complete tree-child sequence for~$N$.
    Then~$N$ displays~$M$ if and only if~$S$ reduces~$M$.
\end{lem}

For a tree-child network~$N$ on~$X$, let~$\mathcal{D}(N)$ denote the set of tree-child networks on~$X$ displayed by~$N$.
For a tree-child sequence~$S$, we write~$\nu(S)$ to denote the set of all valid subsequences of~$S$.
Recall from \Cref{sec:Prelim} that~$M_Q$ denotes the network constructed from a tree-child sequence~$Q$.

\begin{thm}\label{thm:SeqTo}
    Let~$N$ be a tree-child network on~$X$, where~$\abs X\ge2$, and let~$S$ be a minimal complete tree-child sequence for~$N$.
    Then
    \[\Phi_S: \nu(S) \rightarrow \mathcal{D}(N), \quad Q\mapsto M_Q\]
    is well-defined and surjective.
\end{thm}
\begin{proof}
    Let~$Q\in \nu(S)$.
    By \Cref{lem:ValidIsValid},~$Q$ is a tree-child sequence on~$X$, so~$M_Q$ is a tree-child network on~$X$ and~$Q$ is complete for~$M_Q$.
    Then~$S$ reduces~$M_Q$ by \Cref{lem:CompletionReduces}, and so~$N$ displays~$M_Q$ by \Cref{lem:SummaryJanMur}.
    Hence~$\Phi_S$ is well-defined.

    Now let~$M\in\mathcal{D}(N)$.
    By \Cref{lem:SummaryJanMur},~$S$ reduces~$M$.
    Let~$Q$ be the subsequence of~$S$ consisting of the pairs that change the network when~$S$ is applied to~$M$.
    Then~$Q$ reduces~$M$ and is minimal for~$M$.
    Since $\abs X-1$ leaves are removed via a cherry reduction, and since a leaf can be removed at most once, each such leaf is a first coordinate of~$Q$.
    So~$Q\in\nu(S)$.
    By \Cref{lem:ValidIsValid},~$Q$ is a tree-child sequence on~$X$, and so~$Q$ is also minimal for~$M_Q$.
    Both~$M$ and~$M_Q$ are semi-binary and stack-free, and both are reduced by~$Q$, so they belong to the class~$(1a,2b)$ of~\cite{janssen-murakami}.
    This class is reconstructible by \cite[Corollary~1]{janssen-murakami}, so their common minimal complete sequence~$Q$ gives~$M_Q\cong M$.
    Hence~$\Phi_S$ is surjective.
\end{proof}

\begin{exmp}\label{ex:fig1-map}
    Let~$N$ be the network in \Cref{fig:Prelim}(a) with minimal complete tree-child sequence $S=(2,3)(2,1)(3,1)(3,4)(1,4)$.
    A subsequence belongs to~$\nu(S)$ precisely when it keeps~$(1,4)$, at least one of the two pairs beginning with~$2$, and at least one of the two beginning with~$3$.
    The table gives~$\Phi_S\colon\nu(S)\to\mathcal{D}(N)$ on all~$3\cdot 3=9$ valid subsequences. The entry in row~$R$ and column~$C$ is the image of the subsequence~$RC(1,4)$.
    \[
    \begin{array}{c|ccc}
        R\,\backslash\, C & (3,1)(3,4) & (3,4) & (3,1) \\
        \hline
        (2,3)(2,1) & N   & N_1 & N_3 \\
        (2,1)      & N_2 & T_1 & T_2 \\
        (2,3)      & N_4 & T_4 & T_3
    \end{array}
    \]
    For example, $\Phi_S\bigl((2,1)(3,1)(3,4)(1,4)\bigr)=N_2$ in \Cref{fig:Prelim}(d).
    The four trees~$T_1$, $T_2$, $T_3$, and~$T_4$ are pairwise non-isomorphic. The networks~$N_1,N_2,N_3,N_4$ display the pairs~$\{T_1,T_4\}$, $\{T_1,T_2\}$, $\{T_2,T_3\}$, and~$\{T_3,T_4\}$, respectively, so they too are pairwise non-isomorphic.
    Thus~$\Phi_S$ is a bijection for this~$N$, and~$\abs{\mathcal{D}(N)}=9$.

    That said, the map~$\Phi_S$ need not be injective, even when~$N$ is binary.
    In the network~$N_2$ of \Cref{fig:Prelim}(d), subdivide the left outgoing edge of the root's child and the edge into leaf~$2$, and add an edge from the first new vertex to the second.
    The resulting network~$N'$ is binary and tree-child, and a minimal complete tree-child sequence for~$N'$ is
    \[
        S'=(2,1)(3,1)(3,4)(2,1)(1,4).
    \]
    The tree subsequences $(2,1)(3,4)(1,4)$ and $(3,4)(2,1)(1,4)$ of~$S'$ reduce the two cherries of~$T_1$ in opposite orders.
    Both therefore map to~$T_1$ in \Cref{fig:Prelim}(g), so~$\Phi_{S'}$ is not injective.
\end{exmp}

\begin{cor}\label{cor:TreeSubseq}
    Let~$N$ and~$S$ be as in \Cref{thm:SeqTo}.
    Then the trees displayed by~$N$ are exactly the trees~$M_Q$, where~$Q$ is a tree subsequence of~$S$.
\end{cor}
\begin{proof}
    Let~$Q\in\nu(S)$.
    Since~$Q$ is minimal and complete for~$M_Q$, it has~$\abs X-1+r$ pairs~\cite[Lemma~4]{janssen-murakami}, where~$r$ is the number of edges of~$M_Q$ entering a reticulation minus the number of reticulations of~$M_Q$.\footnote{the reticulation number of~$M_Q$, sometimes called its hybridization number.}
    So~$M_Q$ is a tree if and only if~$Q$ has exactly~$\abs X-1$ pairs, that is, if and only if~$Q$ is a tree subsequence.
    The claim follows from \Cref{thm:SeqTo}.
\end{proof}

\section{Counting distinct displayed trees of a binary tree-child network}\label{sec:SharpP}
Recall that we wish to solve the following problem.
\problemdef{\CountDistinctTreesTC}
  {A binary tree-child network~$N$ on leaf set~$X$.}
  {How many distinct rooted binary trees on~$X$ does~$N$ display?}
To prove that \CountDistinctTreesTC{} is $\#P$-hard, we give a polynomial-time Turing reduction from the following $\#P$-complete problem~\cite[Theorem~3.1]{greenhill}.

\problemdef{CountIndependentSets}
  {A finite simple cubic graph $G$.}
  {Count the number of distinct independent sets of~$G$.}

\begin{thm}\label{thm:CDTHard}
    \CountDistinctTreesTC{} is $\#P$-complete under polynomial-time Turing reductions, even for instances where every reticulation has a leaf child and all tree nodes lie on a single directed path, so that every displayed tree is a caterpillar.
\end{thm}

We first give an intuition for the reduction.
Given a finite simple cubic graph~$G$ on~$n$ vertices, we build~$n+1$ words~$W_1,\ldots,W_{n+1}$, from which we construct~$n+1$ binary tree-child networks~$N_1,\ldots,N_{n+1}$ in polynomial time (\Cref{subsec:Reduction} and \Cref{lem:N_kIsTC}).
For~$k\in[n+1]$, let~$D_k$ denote the number of distinct binary trees displayed by~$N_k$.
By \Cref{cor:TreeSubseq},~$D_k$ is the number of distinct trees~$M_Q$, where~$Q$ ranges over the tree subsequences of a minimal complete tree-child sequence~$S_k$ for~$N_k$.
This sequence~$S_k$ is~$W_k$ with each letter~$w$ written as a pair~$(w,y)$, for a fixed leaf~$y$.
Two tree subsequences of~$S_k$ then give the same tree exactly when the letters they keep spell the same word, so~$D_k$ is the number of distinct words obtained from~$W_k$ by keeping one occurrence of each letter.
For~$0\le j\le n$, let~$i_j$ be the number of independent sets of~$G$ of size~$j$, so that~$I_G(t) = \sum_{j=0}^n i_jt^j$ is the independence polynomial.
In \Cref{subsec:TreeCounts}, we show that each~$D_k$ gives rise to an equation involving the independence polynomial coefficients (\Cref{lem:IndepAndD_k}).
Then we obtain a system of~$n+1$ equations with~$i_0,i_1,\ldots, i_n$ as the~$n+1$ variables.
The coefficient matrix is a Vandermonde matrix with distinct input values, which makes it full rank. 
Thus the coefficients~$i_j$ of the independence polynomial are determined uniquely. Their sum~$I_G(1)$ gives the number of independent sets of~$G$.
In \Cref{subsec:K4}, we give a complete reduction for the input graph~$K_4$ (see \Cref{fig:K4}).

\subsection{From cubic graphs to tree-child networks}\label{subsec:Reduction}
We need the following terminology in this subsection.
A \emph{word} over a finite set~$\Sigma$ is a finite sequence of elements of~$\Sigma$, called \emph{letters}. We write a word as~$w_1\cdots w_\ell$, where~$w_i$ is the letter at position~$i$.
A \emph{subword} is obtained by deleting zero or more positions and keeping the remaining letters in their original order.
In our construction, each letter labels a taxon, and repeated occurrences of a letter represent the same taxon.

\paragraph{The words~$W_k$.}
Let~$G=(V,E)$ be a nonempty finite simple cubic graph with~$n=\abs V$ vertices and~$m=\abs E$ edges.
Fix an order $v_1,\ldots,v_n$ on~$V$ and an order on~$E$.
For each~$k\in[n+1]$, we construct a word~$W_k$ from which we will obtain a binary tree-child network~$N_k$.

Introduce letters $a_v,s_v$ for each vertex~$v\in V$, a letter~$e_h$ for each edge~$e\in E$ and copy~$h\in[k]$, and one additional letter~$y$. All these letters are distinct.
We write~$e \ni v$ to mean an edge~$e$ for which~$v$ is an endpoint.
Define a word
\[B_{v,k} = a_v \,[e_h: e\ni v, h\in[k]]\, a_v\, s_v,\]
where the three edges incident to~$v$ occur in the fixed edge order and the copies of each edge occur in increasing order of~$h$ (see \Cref{ex:block}).
We concatenate these words to obtain
\[W_k = B_{v_1,k}B_{v_2,k}\cdots B_{v_n,k} = w_1\cdots w_{\lambda_k},\]
where~$\lambda_k$ denotes the length of~$W_k$.
Each~$a_v$ occurs twice and each~$s_v$ occurs once, which accounts for~$3n$ positions.
Each of the~$km$ edge copies occurs twice, once in the block of each endpoint of its edge, which accounts for~$2km$ positions.
Hence~$\lambda_k = 3n + 2km$.

\paragraph{The networks~$N_k$.}
Let~$X_k = \{y\}\cup \{a_v,s_v: v\in V\}\cup \{e_h: e\in E, h\in[k]\}$. 
Construct a network~$N_k$ on~$X_k$ as follows.
Start with a central path
\[\rho\rightarrow p_{\lambda_k} \rightarrow \cdots \rightarrow p_1 \rightarrow y.\]
For a label~$x$ occurring only at position~$i$ in~$W_k$ (i.e.,~$w_i = x$ and~$w_j\ne x$ for all~$j\ne i$), add an edge~$p_ix$. 
For a label~$x$ occurring at two positions~$i,j$ where~$i<j$ (i.e.,~$w_i=w_j=x$), add a reticulation~$r_x$ with edges~$p_ir_x, p_jr_x, r_xx$.

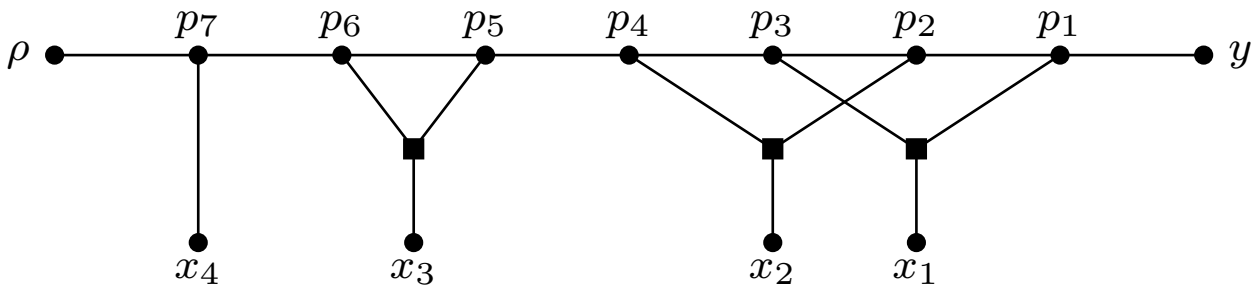
\begin{figure}[htbp]
  \centering
  \begin{tikzpicture}[
      x=0.95cm,y=0.62cm,
      v/.style={circle,fill=black,draw=black,inner sep=0pt,minimum size=3.2pt},
      ret/.style={rectangle,fill=black,draw=black,inner sep=0pt,minimum size=3.6pt},
      e/.style={line width=0.5pt},
      lab/.style={font=\footnotesize,inner sep=1.5pt}
    ]
    \draw[e] (0,0)--(8,0);
    \node[v] at (0,0) {}; \node[lab,left=3pt] at (0,0) {$\rho$};
    \node[v] at (8,0) {}; \node[lab,right=3pt] at (8,0) {$y$};
    \foreach \i in {1,...,7} {
      \node[v] at ({8-\i},0) {}; \node[lab,above=1.5pt] at ({8-\i},0) {$p_\i$};
    }
    \draw[e] (1,0)--(1,-2);
    \node[v] at (1,-2) {}; \node[lab,below=1.5pt] at (1,-2) {$x_4$};
    \draw[e] (3,0)--(2.5,-1) (2,0)--(2.5,-1) (2.5,-1)--(2.5,-2);
    \node[ret] at (2.5,-1) {}; \node[v] at (2.5,-2) {}; \node[lab,below=1.5pt] at (2.5,-2) {$x_3$};
    \draw[e] (6,0)--(5,-1) (4,0)--(5,-1) (5,-1)--(5,-2);
    \node[ret] at (5,-1) {}; \node[v] at (5,-2) {}; \node[lab,below=1.5pt] at (5,-2) {$x_2$};
    \draw[e] (7,0)--(6,-1) (5,0)--(6,-1) (6,-1)--(6,-2);
    \node[ret] at (6,-1) {}; \node[v] at (6,-2) {}; \node[lab,below=1.5pt] at (6,-2) {$x_1$};
  \end{tikzpicture}
  \caption{The construction in \Cref{subsec:Reduction} applied to the word $W=x_1x_2x_1x_2x_3x_3x_4$.
    The path is directed from the root~$\rho$ on the left towards the leaf~$y$ on the right, and all other edges are directed downwards.
    The letter~$x_4$ occurs only at position~$7$ and is a child of~$p_7$.
    Each other letter occurs twice and is the child of a reticulation, drawn as a square, whose parents are the path vertices at its two positions.}
  \label{fig:Word}
\end{figure}

The same construction applies to any word in which every letter occurs once or twice.
As an illustration, \Cref{fig:Word} shows the network obtained from the word~$W=x_1x_2x_1x_2x_3x_3x_4$.
Note that this word is not obtainable from a cubic graph by the block construction above, and that this figure is only used for illustrative purposes.

\paragraph{The sequence~$S_k$ and tree subwords.}
Let~$S_k = (w_1,y)\cdots (w_{\lambda_k},y)$.
Every pair of~$S_k$ has second coordinate~$y$, so~$S_k$ is the word~$W_k$ with each letter~$w$ written as the pair~$(w,y)$.
We call a subword of~$W_k$ a \emph{tree subword} if every letter of~$W_k$ occurs in it exactly once.
Equivalently, a tree subword is obtained from~$W_k$ by deleting one of the two occurrences of each repeated letter.
For a tree subword~$u=x_1\cdots x_\ell$, let~$T_u$ be the tree on~$X_k$ consisting of the path
\[
    \rho\to q_\ell\to\cdots\to q_1\to y
\]
and the edge~$q_jx_j$ for each~$j\in[\ell]$.
All tree nodes of~$T_u$ lie on the path from~$\rho$ to~$y$, so~$T_u$ is a caterpillar, and its leaves other than~$y$, read from~$y$ towards the root, spell~$u$.

We show in \Cref{lem:N_kIsTC} that~$S_k$ is a minimal complete tree-child sequence for~$N_k$.
A tree subsequence of~$S_k$ then keeps exactly one pair~$(w,y)$ for each letter~$w$ of~$W_k$, so the letters it keeps spell a tree subword~$u$.
We also show there that the tree it constructs is~$T_u$, and that distinct tree subwords give distinct trees.
So two tree subsequences of~$S_k$ give the same tree if and only if they spell the same tree subword.

\begin{lem}\label{lem:N_kIsTC}
    The network~$N_k$ is binary and tree-child, with~$2n+km+1$ leaves and~$n+km$ reticulations.
    The sequence~$S_k$ is a minimal complete tree-child sequence for~$N_k$.
    The map~$u\mapsto T_u$ is a bijection from the tree subwords of~$W_k$ to the trees displayed by~$N_k$.
    In particular, every tree displayed by~$N_k$ is a caterpillar.
\end{lem}
\begin{proof}
    Each letter occurs at most twice in~$W_k$, since the two endpoints of an edge of~$G$ are distinct, so the construction is well defined.
    The network~$N_k$ is acyclic, as every edge of the central path points towards~$y$, no edge enters the central path from outside it, and outside the path the only edges go from a reticulation to a leaf.
    That the network is binary follows by construction.
    Indeed, each~$p_i$ has one parent on the central path and has two children, one being on the central path and the other being a leaf or a reticulation. 
    Each reticulation has exactly two incoming edges and one outgoing edge to a leaf. 
    All leaves have indegree~$1$. 
    To see that the network is tree-child, observe that the child~$p_{\lambda_k}$ of~$\rho$ is a tree node, each reticulation has a leaf child, and each tree node, which is necessarily~$p_i$ for some~$i\in[\lambda_k]$, has a child on the central path that is a tree node or a leaf.
    There are~$\lambda_k$ tree nodes (the ones on the central path), $n+km$ reticulations ($n$ contributions from~$a_v$ and $km$ contributions from each edge~$uv$ being contained in both~$B_{u,k}$ and~$B_{v,k}$), and~$\abs{X_k} = 2n+km+1$ leaves.
    \medskip

    We now show that~$S_k$ is tree-child, minimal, and complete.
    Immediately before reducing~$N_k$ by the first pair~$(w_1,y)$ of~$S_k$, the parent of~$y$ is~$p_1$.
    Suppose that~$p_i$ is the parent of~$y$ immediately before reducing the $i$th pair~$(w_i,y)$, and write~$x=w_i$.
    If this is the first occurrence of a repeated letter~$x$, then~$(x,y)$ is a reticulated cherry. Reducing the pair deletes~$p_ir_x$ and suppresses~$r_x$, leaving~$x$ attached to the central path at its later occurrence.
    If this is the second occurrence of~$x$, or if~$x$ occurs only once, then~$(x,y)$ is a cherry and reducing the pair deletes~$x$.
    In both cases~$p_i$ is suppressed, so the new parent of~$y$ is~$p_{i+1}$ if~$i<\lambda_k$, and~$\rho$ otherwise.
    Thus reducing each pair changes the network, and after the last pair only~$\rho\to y$ remains. Since every letter of~$W_k$ occurs as a first coordinate and the only second coordinate is~$y$, the sequence~$S_k$ is tree-child, minimal, and complete.
    \medskip

    We finally show that~$u\mapsto T_u$ is a bijection from the tree subwords of~$W_k$ to the trees displayed by~$N_k$.
    A tree subsequence of~$S_k$ has the form~$Q=(x_1,y)\cdots(x_\ell,y)$, where~$u=x_1\cdots x_\ell$ is a tree subword of~$W_k$, and every tree subword arises in this way.
    Adding the pairs of~$Q$ in reverse order subdivides the edge into~$y$ each time and attaches~$x_\ell,\ldots,x_1$ in turn, so~$M_Q\cong T_u$.
    By \Cref{cor:TreeSubseq}, the displayed trees of~$N_k$ are therefore exactly the trees~$T_u$, which are caterpillars.

    To recover~$u$ from the displayed tree itself, start at~$y$ and traverse upwards towards~$\rho$.
    At the first tree node~$q_1$, one child is~$y$ and its sibling is the leaf~$x_1$.
    At each subsequent tree node~$q_j$, one child is~$q_{j-1}$, the vertex just visited, and the other child is the leaf~$x_j$.
    Reading these leaf labels in the order encountered gives~$x_1\cdots x_\ell$.
    This recovers the word from the labelled tree alone, so~$u\mapsto T_u$ is a bijection.
\end{proof}

\subsection{Recovering the independence polynomial from displayed-tree counts}\label{subsec:TreeCounts}

Recall that~$D_k$ denotes the number of distinct trees displayed by~$N_k$, and that a tree subword of~$W_k$ is obtained by deleting one of the two occurrences of each repeated letter.
By \Cref{lem:N_kIsTC}, $D_k$ equals the number of distinct tree subwords of~$W_k$.
We call a map
\[\omega:E\times [k] \rightarrow V\]
an \emph{assignment} if for each~$h\in[k]$, we have~$\omega(uv,h) = u$ or~$\omega(uv,h) = v$ for every edge~$uv\in E$.
Intuitively, an assignment is a map which assigns to each edge copy one of its endpoints.
Since there are~$km$ edge copies and since each edge copy has two choices, there are~$2^{km}$ assignments.
The copy~$e_h$ of an edge~$e=uv$ occurs twice in~$W_k$, once in~$B_{u,k}$ and once in~$B_{v,k}$.
An assignment~$\omega$ records which of these two occurrences is kept, namely the one in the block of~$\omega(e,h)$.
We say that this occurrence is \emph{kept under~$\omega$}.
A tree subword is thus specified by an assignment together with a choice of one of the two occurrences of~$a_v$ for each~$v\in V$.

We say that a vertex is \emph{hit under $\omega$} if at least one incident edge copy chooses it under~$\omega$, that is,~$v$ is hit if there is an edge~$uv$ and~$h\in[k]$ such that~$\omega(uv,h) = v$.
For each assignment~$\omega$, we write~$U(\omega)$ to denote the set of unhit vertices under~$\omega$.
Note that the set~$U(\omega)$ is independent, since~$k\ge 1$ and every copy of an edge must hit one of its endpoints.

Fix an assignment~$\omega$, and let~$L_{v,k}(\omega)$ denote the ordered list of edge copies that are kept under~$\omega$ in~$B_{v,k}$.
Depending on which occurrence of~$a_v$ is kept, the remaining part of~$B_{v,k}$ in the subword is either (see \Cref{ex:block})
\[a_v\,L_{v,k}(\omega)\,s_v \quad \text{or} \quad L_{v,k}(\omega)\,a_v\,s_v.\]
Note that these two words are distinct exactly when~$v$ is hit.
Indeed,~$v$ is unhit precisely when~$L_{v,k}(\omega)$ is the empty word.

The letters~$s_v$ act as separators.
A tree subword is the concatenation of the remaining parts of~$B_{v_1,k},\ldots,B_{v_n,k}$.
Each~$s_v$ occurs once in~$W_k$, as the last letter of~$B_{v,k}$, so it is kept in every tree subword.
Hence the remaining part of~$B_{v_i,k}$ can be read off from a tree subword.
It consists of the letters after~$s_{v_{i-1}}$, or from the start of the subword if~$i=1$, up to and including~$s_{v_i}$.
So two tree subwords are equal if and only if the remaining parts of all~$n$ blocks agree.
In particular, a tree subword determines the block in which each edge copy is kept, and therefore it determines the assignment.

So for a fixed assignment~$\omega$, each hit vertex contributes a factor of~$2$ to the number of distinct tree subwords, and each unhit vertex contributes a factor of~$1$.
Therefore, there are~$2^{n-\abs{U(\omega)}}$ distinct tree subwords under~$\omega$.
As tree subwords from distinct assignments are distinct, we sum over all assignments to give
\begin{equation}\label{eqn:D_k}
D_k = \sum_{\omega}2^{n-\abs{U(\omega)}}.
\end{equation}

\begin{exmp}\label{ex:block}
Let $e,f,g$ be the edges incident with $v$, in this order,
and let $k=2$. Then
\[
 B_{v,2}=a_v\,e_1e_2f_1f_2g_1g_2\,a_v\,s_v.
\]
Suppose that an assignment $\omega$ assigns the copies $(e,1)$, $(f,2)$,
and $(g,1)$ to $v$, so that
\[
 \omega(e,1)=\omega(f,2)=\omega(g,1)=v,
\]
and assigns the other three incident copies to their
endpoints that are not $v$.
Then
\[
 L_{v,2}(\omega)=e_1f_2g_1.
\]
Keeping the first or second occurrence of $a_v$ gives,
respectively, the distinct words
\[
 a_v\,e_1f_2g_1\,s_v
 \qquad\text{and}\qquad
 e_1f_2g_1\,a_v\,s_v.
\]
Thus, under this assignment~$\omega$, the vertex~$v$ contributes a factor of~$2$ to the number of distinct tree subwords.
If no edge copies were assigned to~$v$, then keeping either occurrence of~$a_v$ would give the same subword~$a_v\,s_v$ as~$L_{v,2}(\omega)$ is empty, so~$v$ would contribute a factor of~$1$.
{\renewcommand{\qedsymbol}{\ensuremath{\lozenge}}\qed}
\end{exmp}

\paragraph{The independence polynomial.}

Recall that~$i_j$ is the number of independent sets of~$G$ of size~$j$.
The independence polynomial is $I_G(t) = \sum_{j=0}^n i_jt^j$, where~$n$ is the number of vertices of~$G$.


\begin{lem}\label{lem:IndepAndD_k}
    For every~$k\in[n+1]$,
    \[\frac{D_k}{2^{n+km}}
 = \sum_{j=0}^{n} i_j \left(-2^{-(3k+1)}\right)^j
 = I_G\!\left(-2^{-(3k+1)}\right).
    \]
\end{lem}
\begin{proof}
    For any finite set~$U$, the binomial theorem gives
    \begin{equation}\label{eqn:binom}
        \displaystyle 2^{-\abs U} = \prod_{v\in U} \left(1 - \frac{1}{2} \right) = \sum_{A\subseteq U} \left(-\frac{1}{2}\right)^{\abs A}.
    \end{equation}
    Dividing \eqref{eqn:D_k} by~$2^n$ and applying \eqref{eqn:binom} with~$U=U(\omega)$ gives
    \begin{align}
         \displaystyle \frac{D_k}{2^n}
            &=\sum_\omega\sum_{A\subseteq U(\omega)}
            \left(-\frac12\right)^{\abs A}\notag\\
            &=\sum_{A\subseteq V}\left(-\frac12\right)^{\abs A}
            \abs{\{\omega:A\subseteq U(\omega)\}},
            \label{eq:exchange}
    \end{align}
    where the second equality follows by exchanging the order of summation.
    If~$A$ contains both endpoints of an edge, every assignment hits at least one of them.
    If~$A$ is independent, its vertices are incident to~$3\abs A$ distinct edges because~$G$ is cubic.
    To leave~$A$ unhit, each of the~$3k\abs A$ copies of these edges must choose its endpoint outside~$A$. Each remaining copy has two choices. Hence
    \[
        \abs{\{\omega:A\subseteq U(\omega)\}} =
        \begin{cases}
            2^{km-3k\abs A} & \text{if } A \text{ is independent},\\
            0 & \text{otherwise}.
        \end{cases}
    \]
    Substituting this into \eqref{eq:exchange} and dividing by~$2^{km}$ gives
    \[\frac{D_k}{2^{n+km}} = \sum_{\substack{A\subseteq V\\ A\text{ independent}}} \bigl(-2^{-(3k+1)}\bigr)^{|A|} = \sum_{j=0}^{n} i_j \bigl(-2^{-(3k+1)}\bigr)^j = I_G\bigl(-2^{-(3k+1)}\bigr),\]
    where the second equality follows by grouping independent sets by their size, since there are~$i_j$ independent sets of size~$j$, each contributing~$\bigl(-2^{-(3k+1)}\bigr)^j$.
\end{proof}

We are now ready to prove \Cref{thm:CDTHard}.

\begin{proof}[Proof of \Cref{thm:CDTHard}]
    We first show that \CountDistinctTreesTC{} is in~$\#P$.
    Fix an order on the leaf set~$X$ of the input network~$N$.
    We encode a binary tree~$T$ by its \emph{lexicographically ordered Newick string}. We omit the root of outdegree~$1$ and, at each branching vertex, write first the child subtree containing the smallest leaf below that vertex.
    For example, the tree~$T_1$ in \Cref{fig:Prelim}(g) would have the lexicographically ordered Newick string \texttt{((1,2),(3,4));}  instead of the 7 other possibilities representing the same tree.
    So each tree has exactly one corresponding encoding as a string, of length polynomial in the input size.
    We can check the encoding in polynomial time. Since~$N$ is a binary tree-child network, we can also decide in polynomial time whether~$N$ displays~$T$~\cite{van2010locating}.
    Thus, the accepting certificates are in bijection with the distinct trees displayed by~$N$, and so \CountDistinctTreesTC{} is in~$\#P$.
    \medskip

    Given an instance~$G$ of \PROB{CountIndependentSets}, construct~$N_1,\ldots,N_{n+1}$ in polynomial time.
    Indeed, each~$N_k$ has one root,~$\lambda_k=3n+2km$ tree nodes,~$n+km$ reticulations, and~$2n+km+1$ leaves, so it has~$6n+4km+2\le 6n^2+12n+2$ vertices, as~$k\le n+1$ and~$m=3n/2$.
    By \Cref{lem:N_kIsTC}, these are binary tree-child networks whose displayed trees are caterpillars.
    By construction, every reticulation of~$N_k$ has a leaf child and all tree nodes of~$N_k$ lie on the central path.
    Query the \CountDistinctTreesTC{} oracle on each~$N_k$ to obtain~$D_k$.
    Let us write~$x_k = -2^{-(3k+1)}$ and~$b_k = D_k / 2^{n+km}$.
    By \Cref{lem:IndepAndD_k},~$b_k = I_G(x_k)$ for all~$k\in[n+1]$. 
    We can write this as the following system of equations.
    \begin{equation}\label{eq:vandermonde}
        \begin{pmatrix}
            1&x_1&\cdots&x_1^n\\
            1&x_2&\cdots&x_2^n\\
            \vdots&\vdots&&\vdots\\
            1&x_{n+1}&\cdots&x_{n+1}^n
        \end{pmatrix}
        \begin{pmatrix}i_0\\i_1\\\vdots\\i_n\end{pmatrix}
        =\begin{pmatrix}b_1\\b_2\\\vdots\\b_{n+1}\end{pmatrix}.
    \end{equation}
    Since~$x_{k+1}=x_k/8$, the values~$x_1,\ldots,x_{n+1}$ are pairwise distinct, and so the Vandermonde matrix is invertible.
    Every entry of the matrix and of the right-hand side is a rational number with~$O(n^2)$ bits, since~$x_k^j$ has denominator~$2^{(3k+1)j}$ and~$D_k\le 2^{n+km}$, where~$k\le n+1$,~$j\le n$, and~$m=3n/2$.
    So Gaussian elimination recovers~$i_0,\ldots,i_n$ in time polynomial in~$n$. Returning~$I_G(1)=\sum_{j=0}^n i_j$ completes the reduction.
\end{proof}

\subsection{Example: reduction from \texorpdfstring{$K_4$}{K4}}\label{subsec:K4}

\begin{figure}[htbp]
  \centering
  \begin{tikzpicture}[
      x=0.47cm,y=0.36cm,
      v/.style={circle,fill=black,draw=black,inner sep=0pt,minimum size=3.2pt},
      ret/.style={rectangle,fill=black,draw=black,inner sep=0pt,minimum size=3.6pt},
      e/.style={line width=0.5pt},
      cut/.style={line width=0.5pt,densely dashed,black!60},
      lab/.style={font=\scriptsize,inner sep=1.5pt},
      panel/.style={font=\footnotesize,align=center,anchor=north}
    ]
    \begin{scope}[shift={(25,0)},xscale=-1]
    \draw[e] (0,0)--(25,0);
    \foreach \i in {1,...,24} {\node[v] at (\i,0) {};}
    \node[v] at (0,0) {}; \node[lab,right=3pt] at (0,0) {$y$};
    \node[v] at (25,0) {}; \node[lab,left=3pt] at (25,0) {$\rho$};
    \node[lab,above=1pt] at (1,0) {$p_1$};
    \node[lab,above=1pt] at (24,0) {$p_{24}$};
    \foreach \v in {1,2,3,4} {
      \pgfmathtruncatemacro{\i}{6*\v-5}
      \draw[e]   (\i,0)--({\i+2},-1.3);
      \draw[cut] ({\i+4},0)--({\i+2},-1.3);
      \draw[e]   ({\i+2},-1.3)--({\i+2},-2.6);
      \node[ret] at ({\i+2},-1.3) {};
      \node[v] at ({\i+2},-2.6) {}; \node[lab,below=1.5pt] at ({\i+2},-2.6) {$a_\v$};
      \draw[e] ({\i+5},0)--({\i+5},-2.6);
      \node[v] at ({\i+5},-2.6) {}; \node[lab,below=1.5pt] at ({\i+5},-2.6) {$s_\v$};
      \draw[decorate,decoration={brace,amplitude=3pt},line width=0.4pt] ({\i-0.3},-4.4)--({\i+5.3},-4.4)
        node[midway,below=3pt,font=\scriptsize] {$B_{\v,1}$};
    }
    \newcommand{\earc}[7]{%
      \pgfmathsetmacro{\rad}{(#2-#1)/2}
      \draw[#5] (#1,0) arc[start angle=180,end angle=90,x radius=\rad,y radius=#3];
      \draw[#6] (#2,0) arc[start angle=0,end angle=90,x radius=\rad,y radius=#3];
      \draw[e] ({#1+\rad},#3)--({#1+\rad},{#3-1.2});
      \node[ret] at ({#1+\rad},#3) {};
      \node[v] at ({#1+\rad},{#3-1.2}) {};
      \node[lab,#7] at ({#1+\rad},{#3-1.2}) {$e_{#4}$};
    }
    \earc{2}{8}{2.6}{12}{cut}{e}{left}
    \earc{9}{15}{2.6}{23}{e}{cut}{left}
    \earc{16}{22}{2.6}{34}{e}{cut}{right}
    \earc{3}{14}{4.6}{13}{cut}{e}{left}
    \earc{10}{21}{4.6}{24}{e}{cut}{left}
    \earc{4}{20}{7.4}{14}{cut}{e}{left}
    \node[panel] at (12.5,-6.6) {(b)};

    \end{scope}
    \begin{scope}[shift={(-0.6,5.0)},x=1.05cm,y=1.05cm]
      \foreach \n/\px/\py in {1/0/1,2/1/1,3/1/0,4/0/0} {\coordinate (k\n) at (\px,\py);}
      \foreach \a/\b in {1/2,1/3,1/4,2/3,2/4,3/4} {\draw[e] (k\a)--(k\b);}
      \foreach \n/\pos in {1/above left,2/above right,3/below right,4/below left} {
        \node[v] at (k\n) {}; \node[lab,\pos] at (k\n) {$\n$};}
      \node[panel] at (0.5,-0.3) {(a)};
    \end{scope}

    \begin{scope}[shift={(25,-10.6)},xscale=-1]
      \draw[e] (0,0)--(25,0);
      \node[v] at (0,0) {}; \node[lab,right=3pt] at (0,0) {$y$};
      \node[v] at (25,0) {}; \node[lab,left=3pt] at (25,0) {$\rho$};
      \foreach \l [count=\j] in {a_1,s_1,a_2,e_{12},e_{23},e_{24},s_2,a_3,e_{13},e_{34},s_3,a_4,e_{14},s_4} {
        \pgfmathsetmacro{\px}{\j*25/15}
        \draw[e] (\px,0)--(\px,-1.5);
        \node[v] at (\px,0) {}; \node[v] at (\px,-1.5) {};
        \node[lab,below=1.5pt] at (\px,-1.5) {$\l$};
      }
      \node[panel] at (12.5,-3.0) {(c)};
    \end{scope}
  \end{tikzpicture}
  \caption{The reduction for~$K_4$ with~$k=1$.
    (a)~The graph~$K_4$.
    (b)~The network~$N_1$, drawn with the root~$\rho$ on the left and the leaf~$y$ on the right, so that the path is directed from~$\rho$ towards~$y$ and the letters of~$W_1$ are read from right to left.
    Reticulations are drawn as squares. Edges from the path go upwards to the reticulations above it and downwards to the vertices below it, and each reticulation has an edge directed down to its leaf.
    (c)~The displayed tree obtained from~(b) by deleting the dashed edges and suppressing vertices.
    It corresponds to the assignment~$\omega$ of \Cref{subsec:K4}, where we keep the first occurrence of each~$a_v$.}
  \label{fig:K4}
\end{figure}
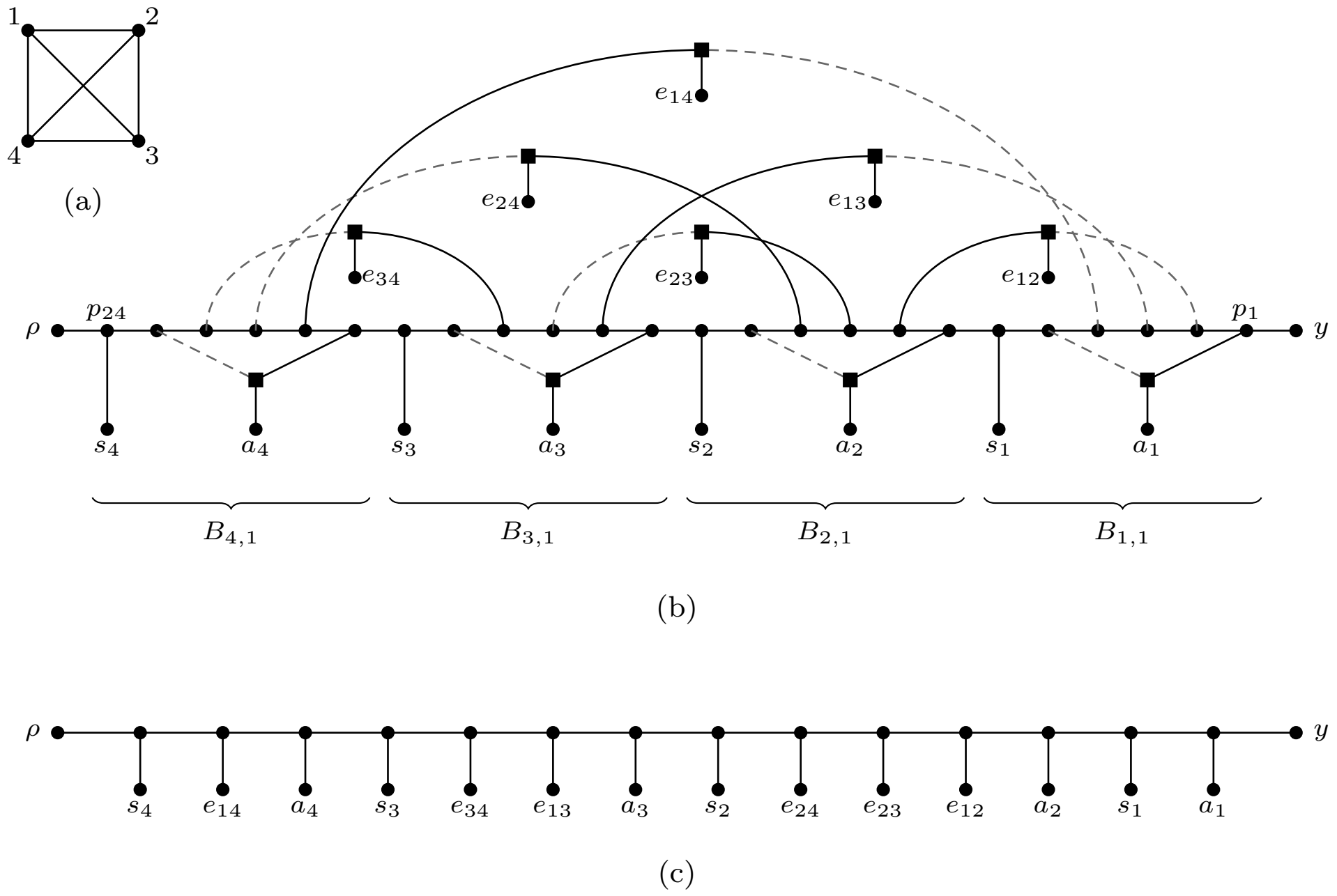

We give the reduction on the complete graph~$K_4$, which is cubic with~$n=4$ vertices and~$m=6$ edges.
Any two vertices of~$K_4$ are adjacent, so its independent sets are the empty set and the four singletons.
Hence~$I_{K_4}(t)=1+4t$, and the reduction should return~$I_{K_4}(1)=5$.
We illustrate the reduction in \Cref{fig:K4}.

\paragraph{The words.}
Label the vertices~$1,2,3,4$, write~$e_{uv}$ for the edge with endpoints~$u<v$, and order the edges lexicographically: $e_{12},e_{13},e_{14},e_{23},e_{24},e_{34}$.
For~$k=1$ each edge has a single copy, so we omit the copy index.
The four blocks are
\[
  \begin{aligned}
    B_{1,1}&=a_1\,e_{12}\,e_{13}\,e_{14}\,a_1\,s_1, &\qquad
    B_{2,1}&=a_2\,e_{12}\,e_{23}\,e_{24}\,a_2\,s_2,\\
    B_{3,1}&=a_3\,e_{13}\,e_{23}\,e_{34}\,a_3\,s_3, &\qquad
    B_{4,1}&=a_4\,e_{14}\,e_{24}\,e_{34}\,a_4\,s_4,
  \end{aligned}
\]
and~$W_1=B_{1,1}B_{2,1}B_{3,1}B_{4,1}$ has~$\lambda_1=3n+2m=24$ letters.
Each edge letter occurs twice, once in the block of each of its endpoints. For instance,~$e_{12}$ occurs in~$B_{1,1}$ and in~$B_{2,1}$.
For~$k=2$, each edge letter~$e_{uv}$ is replaced by its two copies~$e_{uv,1}\,e_{uv,2}$. 
For example,
\[
  B_{1,2}=a_1\,e_{12,1}\,e_{12,2}\,e_{13,1}\,e_{13,2}\,e_{14,1}\,e_{14,2}\,a_1\,s_1,
\]
and~$W_2$ has~$\lambda_2=3n+4m=36$ letters.
By \Cref{lem:N_kIsTC}, the network~$N_1$ has~$15$ leaves and~$10$ reticulations, and~$N_2$ has~$21$ leaves and~$16$ reticulations.
The network~$N_1$ is shown in \Cref{fig:K4}(b).

The general reduction queries all~$n+1=5$ networks for this input. To illustrate with just~$N_1$ and~$N_2$, we use the fact that~$i_0=1$ and~$i_3=i_4=0$.
The first identity counts the empty set. For the other two, an independent set~$A$ in a cubic graph has~$3\abs A$ distinct incident edges, so~$3\abs A\le m=3n/2$ and here~$\abs A\le 2$.
Below we recover the two coefficients~$i_1$ and~$i_2$ from the displayed-tree counts~$D_1$ and~$D_2$.

\paragraph{A single assignment.}
Let~$k=1$, and let~$\omega$ assign the edges~$e_{12},e_{13},e_{14}$ to their endpoints~$2,3,4$, respectively, and the edges~$e_{23},e_{24},e_{34}$ to~$2,2,3$, respectively.
No edge is assigned to vertex~$1$, so~$U(\omega)=\{1\}$.
The edge letters kept in each block are
\[
  L_{1,1}(\omega)=\text{(empty)},\quad
  L_{2,1}(\omega)=e_{12}\,e_{23}\,e_{24},\quad
  L_{3,1}(\omega)=e_{13}\,e_{34},\quad
  L_{4,1}(\omega)=e_{14}.
\]
Since vertex~$1$ is unhit, both occurrences of~$a_1$ give the same remaining part~$a_1\,s_1$ of~$B_{1,1}$.
Each of the vertices~$2,3,4$ is hit, so its block has two distinct remaining parts. For vertex~$2$ these are
\[
  a_2\,e_{12}\,e_{23}\,e_{24}\,s_2
  \qquad\text{and}\qquad
  e_{12}\,e_{23}\,e_{24}\,a_2\,s_2.
\]
Hence~$\omega$ gives~$2^3=2^{n-\abs{U(\omega)}}$ distinct tree subwords, and so~$8$ distinct displayed trees of~$N_1$, as in~\eqref{eqn:D_k}.
One of these trees is shown in \Cref{fig:K4}(c).
In total there are~$2^{km}$ assignments, since each of the~$km$ edge copies chooses one of its two endpoints.
So there are $2^6=64$ assignments for~$k=1$ and~$2^{12}=4096$ for~$k=2$.

\paragraph{Counting the displayed trees.}
Now let~$1\le k\le 5$, as~$n=4$.
Since any two vertices of~$K_4$ are adjacent, at most one vertex is unhit under any assignment.
A fixed vertex~$v$ is unhit exactly when each of the~$3k$ copies of the three edges at~$v$ is assigned to its other endpoint, while the~$3k$ copies of the other three edges are free.
So~$v$ is unhit under~$2^{3k}$ of the~$2^{6k}$ assignments.
As no two vertices are unhit at the same time, exactly~$4\cdot 2^{3k}$ assignments have one unhit vertex, and the remaining~$2^{6k}-4\cdot 2^{3k}$ have none.
By~\eqref{eqn:D_k}, each assignment of the first kind gives~$2^3$ tree subwords and each of the second kind gives~$2^4$, so
\[
  \begin{aligned}
    D_k &= \sum_{\omega} 2^{n-\abs{U(\omega)}}\\
        &= \sum_{\omega:\,\abs{U(\omega)}=1} 2^{n-1} + \sum_{\omega:\,\abs{U(\omega)}=0} 2^{n}\\
        &= 2^3\cdot 4\cdot 2^{3k} + 2^4\bigl(2^{6k}-4\cdot 2^{3k}\bigr)\\
        &= 2^{6k+4}-2^{3k+5}.
  \end{aligned}
\]
For~$k=1,2$ this gives the following counts.
\begin{center}
  \begin{tabular}{@{}cccc@{}}
    \toprule
    $k$ & assignments with one unhit vertex & assignments with none & $D_k$\\
    \midrule
    $1$ & $32$  & $32$   & $768$\\
    $2$ & $256$ & $3840$ & $63\,488$\\
    \bottomrule
  \end{tabular}
\end{center}
Dividing by~$2^{n+km}=2^{6k+4}$ gives
\[
  \frac{D_k}{2^{6k+4}} = 1-4\cdot 2^{-(3k+1)} = I_{K_4}\bigl(-2^{-(3k+1)}\bigr),
\]
in agreement with \Cref{lem:IndepAndD_k}.
In particular,
\[
  \frac{D_1}{2^{10}}=\frac34=I_{K_4}\Bigl(-\frac{1}{16}\Bigr)
  \qquad\text{and}\qquad
  \frac{D_2}{2^{16}}=\frac{31}{32}=I_{K_4}\Bigl(-\frac{1}{128}\Bigr).
\]

\paragraph{Recovering the number of independent sets.}
With~$I_{K_4}(t)=1+i_1t+i_2t^2$, the values~$D_1$ and~$D_2$ give
\[
  1-\frac{i_1}{16}+\frac{i_2}{256}=\frac34
  \qquad\text{and}\qquad
  1-\frac{i_1}{128}+\frac{i_2}{16384}=\frac{31}{32}.
\]
Multiplying the first equation by~$16$ and the second by~$128$, and rearranging, gives
\[
  i_1-\frac{i_2}{16}=4
  \qquad\text{and}\qquad
  i_1-\frac{i_2}{128}=4.
\]
Subtracting one from the other gives~$i_2=0$, and then~$i_1=4$.
The reduction therefore returns~$I_{K_4}(1)=1+4+0=5$, the number of independent sets of~$K_4$ including the empty set.

\section*{Acknowledgments}
\noindent The author thanks Charles Semple for nice discussions surrounding displayed trees of networks, during which the ideas for considering subsequences emerged.

\section*{Declaration of generative AI use}
\noindent The author used ChatGPT (OpenAI) and Claude (Anthropic) to explore proof strategies, to polish the manuscript, and to prepare figures.
The idea of using subsequences of tree-child sequences to study the networks displayed by a tree-child network is due to the author, without the use of these tools.
The $\#P$-hardness reduction in \Cref{sec:SharpP} was developed using these tools and was found on 18 September, 2026.
The author has checked all of the content and takes full responsibility for all claims and arguments in the paper.

\bibliography{z.bib}
\bibliographystyle{alphaurl}

\end{document}